\documentclass[11pt, oneside]{article}   	
\usepackage{geometry}                		
\usepackage{graphicx}				
\usepackage{amssymb}
\usepackage{amsmath}
\usepackage{amsthm}
\usepackage{harpoon}
\usepackage{accents}

\usepackage{tikz}  
\usepackage{float}
\restylefloat{table}
\usepackage{mathrsfs}
\usepackage{verbatim}
\usepackage{enumitem}  

\usetikzlibrary{positioning,chains,fit,shapes,calc}  

\newtheorem{theorem}{Theorem}
\newtheorem{lemma}{Lemma}
\newtheorem{definition}{Definition}

\newtheorem{remark}{Remark}

\newcommand{\ppp}{\[\begin{aligned}}
\newcommand{\ooo}{\end{aligned}\]}

\begin{document}
\title{A formula for finite sums in base 2}
\author{Mario DeFranco}

\maketitle

\abstract{For an integer $m\geq0$, we prove a formula for addition of $m$ arbitrary numbers in $\mathbb{R}$ or $\mathbb{Q}_2$ expressed in base 2. The formula expresses the digits of the sum as a weighted generating function for what we call $m$-dyadic partitions of 1. This generating function is in the canonical multi-linear form for Boolean polynomials. We show that these partitions have a recursive structure which we interpret using certain trees. This paper builds upon the work of \cite{DeFranco} and also that of \cite{Dai} Dai, Dai, and Xu, who consider formulas for $p$-adic addition of two arbitrary numbers.}

\section{Introduction} 

For an integer $m \geq 0$, suppose we have $m$ real numbers $b_1, \ldots b_m$ expressed in base 2 notation. In this paper, we prove a formula in Theorem \ref{t formula} for the $i$-th base-2 digit of their sum. Let $R$ denote the ring of Boolean polynomials from Definition 1 of \cite{DeFranco} which we repeat here: 
\begin{definition}
For indeterminates $x_1, x_2, \ldots$, let $I$ denote te ideal 
\[
I = \langle \{ x_1^2-x_1,x_2^2-x_2 \ldots, \} \rangle
\]
and let $R$ denote 
\[
R = \mathbb{F}_2[x_1,x_2, \ldots]/I.
\]
\end{definition} 

We may think of the digits of the $b_i$ as elements in $\{ 0,1\}$, or of the field $\mathbb{F}_2$, or more generally as elements of $R$. We take the latter view which allows to express the formula for the sum using Boolean polynomials. We formalizer these notions in Section \ref{B}, where we give a formula for addition that holds in $\mathbb{R}$ or $\mathbb{Q}_2$. The main result Theorem \ref{t formula} is obtained after applying all possible cancellation in $R$, i.e. it is expressed as a multilinear polynomial in the digits of the $b_i$ with each term appearing having coefficient 1. 

The formula is essentially a generating function for what we call $m$-dyadic partitions of 1 (Section \ref{dyadic partitions}). The only 1-dyadic partition of 1 consists of one part: 1. The 2-dyadic partitions of 1 are of the form for integer $n>1$. 
\[
2^{-n}+ \sum_{k=-n}^{-1}2^k =1.
\]

We show how all $m$-dyadic partitions of 1 are built recursively out of the above partitions. We also present an interpretation of this recursive structure using trees.  

These formulas may be useful as a step to obtaining a formula for multiplication of two arbitrary real numbers which can then be used to construct Boolean polynomial characteristic functions for integer primes. 

\section{The group $B_\sim$} \label{B}
\begin{definition} 
Let $B$ denote the set of doubly infinite sequences $b$ 
\[
b = (b(i))_{i=-\infty}^\infty
\]
with $b(i) \in R$, where we as usual denote the set of $\mathbb{F}_2$ as $\{ 0,1\}$. We say that two elements $b_1, b_2 \in B$ are equivalent if there exists some integer $n$ such that 
\[
b_1(i) = 
\begin{cases} 1 \text{ if } i<n \\ 
0 \text{ if } i=n\\
b_2(i) \text{ otherwise}
\end{cases}
\]
and 
\[
b_2(i) = 
\begin{cases} 0 \text{ if } i<n \\ 
1 \text{ if } i=n.
\end{cases}
\]
Let $\sim$ denote this equivalence relation, and let $B_\sim$ denote the set $B$ equipped with $\sim$. 
Define addition in $B_\sim$ by
\begin{equation}\label{add rule}
(b_1+b_2)(i) = b_1(i)+b_2(i) + \sum_{j=1}^\infty b_1(i-j)b_2(i-j)\prod_{k=i-j+1}^{i-1}(b_1(k)+b_2(k))
\end{equation}
as an element of $\mathbb{F}_2$. 
\end{definition}

\begin{lemma}
The addition rule \eqref{add rule} on $B_\sim$ is well-defined. 
\end{lemma}
\begin{proof}
The sum in \eqref{add rule} has at most index $j$ whose term is non-zero. For if there is some $j_0$ such that the term is non-zero, then 
\[
b_1(i-j_0) = b_2(i-j_0) =1;
\]
therefore
\[
b_1(i-j_0) + b_2(i-j_0) =0
\]
is a factor of each term with $j>j_0$. Thus the sequence $b_1+b_2$ is well-defined as an element of $B_\sim$. 
\end{proof}

\begin{definition} 
Define $(\mathbb{R},+) \subset B_\sim$ as the set of elements $b \in B_\sim$ such that for each $b$, there exists an $N$ such that exactly one of the following holds: 
\begin{align}
 \text{1. if $i>N$, then $b(i) = 0$.} \label{pos cond}\\
\text{ 2. if $i>N$, then $b(i) = 1$.} \label{neg cond}
 \end{align}
 
Define $(\mathbb{Q}_2,+) \subset B_\sim$ as the set of elements $b \in B_\sim$ such that for each $b$, there exists an $N$ such that 

\begin{align} \label{q2 cond}
\text{if $i<N$, then $b(i) = 0$. }
\end{align}
\end{definition}

\begin{lemma}
The set $(\mathbb{R},+) \subset B_\sim$ is isomorphic to the group of real numbers under addition. 
\end{lemma}
\begin{proof} 
Elements in $(\mathbb{R},+) \subset B_\sim$ determine real numbers by the usual base-2 representation of real numbers. 
The numbers $x \in \mathbb{R}$ with $x<0$ correspond to elements in $B+\sim$ satisfying condition \eqref{neg cond}. 

We prove that the addition definition \eqref{add rule} agrees with the usual definition of addition on $\mathbb{R}$ which we denote by $+_{\mathbb{R}}$. It is proved in \cite{DeFranco} that the addition definition \eqref{add rule} agrees with addition in $\mathbb{Q}_2$, and thus also agrees with addition of elements in $\mathbb{R}$ satisfying condition \eqref{q2 cond}. Therefore assume for $x_1, x_2 \in (\mathbb{R},+)$ that $x_1$ does not satisfy \eqref{q2 cond}. Then, without loss of generality, there are infinitely many indices $-i_k$ for $i_k>0$ such that 
\[
x_1(-i_k) =1. 
\]
We write $-j_k<0$ for those indices where 
\[
x_1(-j_k) = x_2(-j_k).
\]
We consider the digits in the intervals $[-j_{k+1}, -j_{k}-1]$. If $x_1(-j_{k+1})=1$, then 
\[
x_1(-j_{k+1})2^{-j_{k+1}}+x_2(-j_{k+1})2^{-j_{k+1}} + \sum_{i=-j_{k+1}}^{-j_{k}-1} (x_1(i)+x_2(i))2^{i} = 2^{-j_k}.
 \]
We check for each of the digits in the sum $x_1+_{\mathbb{R} }x_2$ agrees with the rule \eqref{add rule}. It also straightforward to check that \eqref{add rule} agrees with $+_{\mathbb{R} }$ independent of the equivalence class representative in $B_\sim$ and also using negative numbers. This completes the proof. 
\end{proof}

\section{$m$-dyadic partitions of 1} \label{dyadic partitions}
\begin{definition}
For an integer $m \geq 0$, define an $m$-dyadic partition of 1 to be a finite multi-set $\lambda$ of non-positive integers such that, with $\lambda(-i)$ denoting the multiplicity of the integer $-i$, 
\[
\sum_{i=0}^\infty \lambda(-i) 2^{-i}=1
\] 
and such that  $0 \leq \lambda(-i) \leq m$. Define a labeled $m$-dyadic partition of 1 to a be an $m$-dyadic partition of 1 $\lambda$ such that each element $x$ of the multiset $\lambda$ is labeled with an integer $l(x)$, with $1 \leq l(x) \leq m$, and such that is if two elements $x$ and $y$ of the multiset correspond to the same integer, then 
\begin{equation} \label{distinct labels}
l(x) \neq l(y). 
\end{equation}
Let $\Lambda_m$ denote the set of all such labeled $m$-dyadic partitions of 1. Let $\Lambda_{m,n} \subset \Lambda_m$ denote the subset consisting of those $\lambda$ with 
\[
\sum_{i=0}^\infty \lambda(-i) = n.
\] 
Given $m$ elements of $B$ 
\[
\vec{b} = (b_1, \ldots, b_m)
\]
 and for $\lambda \in \Lambda_m$ and $ i \in \mathbb{Z}$, define $f_i(\lambda, \vec{b})$ to be 
\[
\prod_{x \in \lambda} b_{l(x)}(i+x).
\]
\end{definition}

\begin{remark} 
$\Lambda_1$ consists of the single partition $\lambda$ where $\lambda(0)=1$ and all other $\lambda(i)=0$. 
$\Lambda_2$ consists of partitions of the form $\lambda$ where for some $k$
\[
\lambda(k) =2, \,\,\,\, \lambda(i)=1
\]
for $k<i$, and all other $\lambda(i) =0$. 
\end{remark}

\section{$\sigma$-sequences} \label{sigma}
\begin{definition} 
For integers $i \leq j$, define multisets $\sigma(i)$ and $\sigma(i,j)$ as follows: 
a type-2 $\sigma$ is of the form 
\[
\sigma(i,j) = \{ i,i, i+1, i+2, \ldots, j \}
\]
where $i$ appears twice and $k$ appears once for $i+1 \leq k \leq j$, with 
\[
\sigma(j,j) = \{ j,j\};
\]
 and a type-1 $\sigma$ is of the form
\[
\sigma(i) = \{ i \}. 
\]
Define 
\[
r(\sigma(i,j)) = j+1
\]
and 
\[
r(\sigma(i)) = i.
\]
Define a a $\sigma$-sequence $\tau$ 
\[
\tau =(\sigma_k)_{k=1}^n
\]
where each $\sigma_k$ is of the type-1  
\[
\sigma_k = \sigma(i_k) \,\,\,\, 
\]
or of type-2 
\[
 \sigma(i_k, j_k)
\]
such that if $\sigma(i,j)$ is in $\tau$, then $\sigma(j+1)$ is not in $\tau$, i.e. the numbers 
\[
r(\sigma_k)
\]
are distinct.
Assume $r(\sigma_k) < r(\sigma_{k+1})$.
We say that $\sigma_k \in \tau$ and define 
\[
\ell(\tau) = n. 
\]
We say that $\tau$ is disjoint if the $\sigma_k$ are pairwise-disjoint. We consider $\tau$ to also be a multiset formed as the multiset union of the $\sigma_k$. 

Define a marked $\sigma$-sequence to be a disjoint $\sigma$-sequence $\tau$ such that each element of $\tau$ is either marked or unmarked, and such that if the integer $i$ in $\tau$ has multiplicity 2, then one element that corresponds to $i$ is marked and the other is unmarked. Let $w(\tau)$ denote the number of marked elements in $\tau$. We say that a disjoint $\sigma$-sequence $\tau_2$ respects a marked $\sigma$-sequence $\tau_1$ if the following sets of integers are equal:
\[
\{ r(\sigma_k)\colon \sigma_k \in\tau_2\} = \{ i \colon i \text{ is unmarked in } \tau_1\}.
\]
Define a \emph{respecting $m$-tuple} $\vec{\tau}$ to be an $m$-tuple 
\[
\vec{\tau}=(\tau_1, \ldots,  \tau_m)
\] 
where each $\tau_i$ is a marked $\sigma$-sequence; $\tau_{i+1}$ respects $\tau_i$; $\tau_1 = (\sigma_1)$ with $r(\sigma_1)=0$; and every element in $\tau_m$ is marked. The last condition implies that $\tau_m$ cannot have any $\sigma$'s of type 2. We allow $\tau_i$ to be empty. Let $W_{m,n}$ denote the set of respecting $m$-tuples such that 
\[
\sum_{i=1}^m w(\tau_i)= n.
\]
\end{definition}
\begin{definition}
Define a map $g$
\[
g \colon W_{m,n} \rightarrow \Lambda_{m,n}
\]
by constructing $\lambda \in \Lambda_{m,n}$ as follows. If the integer $i$ marked in $\tau_k$, then include $i$ in the multiset $\lambda$ with label $k$. 
\end{definition}

\begin{lemma} 
The map $g$ is well-defined.
\end{lemma} 
\begin{proof}
The disjoint assumption on $\tau_k$ and the assumption that for elements of multiplicity 2, only of them is labeled, implies that condition \eqref{distinct labels} is satisfied. Thus we must prove that 
\[
\sum_{i=0}^\infty \lambda(-i) 2^{-i} = 1.
\]   
We prove this by induction on $m$. It is true for $m=1$ because  $\Lambda_{1,n}$ is non-empty only when $n=1$, in which case it consists of the single 1-dyadic partition $\lambda$ of 1 with $\lambda(0)=1$. Likewise $W_{1,n}$ is only non-empty when $n=1$ in which case $\tau_1=\sigma(0)$ and $0$ is marked. This proves the base case. 
Assume the statement is true for some $m \geq 1$. Given a respecting $(m+1)$-tuple $\vec{\tau}$ with $g(\vec{\tau})= \lambda$, we construct a respecting $m$-tuple $\vec{\tau'}$ with $g(\vec{\tau'})= \lambda'$, so that
\begin{equation}\label{lambda' contribution}
\sum_{i=0}^\infty \lambda'(-i) 2^{-i} = \sum_{i=0}^\infty \lambda(-i) 2^{-i}. 
\end{equation}
Since the left side of the above equation is equal to 1 by the induction hypothesis, we will be done. 

We set $\tau_i' = \tau_i$ for $1 \leq i \leq m-1$. Let $k$ be the maximal index such that $\sigma_k  \in \tau_{m+1}$ is of type 2. Then by construction each element of the multiset $\sigma_k = \sigma(i,j)$ is marked either in $\tau_m$ or $\tau_{m+1}$. These marked elements contribute the sum 
\begin{equation} \label{old contribution}
2^i+\sum_{h=i}^j 2^h = 2^{j+1}.
\end{equation}
Also by definition $\sigma(j+1) \notin \tau_{m}$, and $j+1$ is not in the multiset $\tau_m$ because the only way it could be is if there were a $\sigma(j,j')$ in $\tau_m$, which would contradict the maximality of $k$. Therefore we set $\tilde{\tau}_m$to be obtained from $\tau_m$ by replacing $\sigma_k$ with $\sigma(j+1)$ and marking $j+1$. This new $\sigma$ thus contributes 
\[
2^{j+1}
\]
which is equal to \eqref{old contribution}. This $\tilde{\tau}_m$ is thus disjoint $\sigma$-sequence that respects $\tau_{m-1}$. We thus iteratively apply this process to $\tilde{\tau}_m$ until all the $\sigma$'s of type 2 have been removed. In the resulting $\sigma$-sequence $\tau_m''$, any unmarked $i$ must correspond to a marked $i$ in a type 1 $\sigma$'s in $\tau_{m+1}$ by construction. Thus mark any unmarked $i$ in $\tau_m''$, and call the resulting $\sigma$-sequence $\tau_m'$. This $\tau'_m$ is still a disjoint $\sigma$-sequence that respects $\tau_{m-1}$.This proves equation \eqref{lambda' contribution} and completes the proof.  
\end{proof}

\begin{lemma}
The map $g$ is a bijection. 
\end{lemma}
\begin{proof}
 We define $g^{-1}$ as follows. Given $\lambda \in \Lambda_{m,n}$, we inductively define $\tau_{i}, 1 \leq i \leq m-1$. Given two sets of integers $S_1$ and $S_2$ and an integer $L$, let $k_1$ and $k_2$ be integers such that $k_1 \in S_1 \cap S_2$; each $k$ with $k_1 < k \leq k_2$ is in exactly one of $S_1$ or $S_2$; either $k_2=L$ or $k_2 +1 \notin S_1 \cup S_2$; and $k_1$ is maximal. Now let $S_1$ be the set of integers in $\lambda$ labeled $m-1$, let $S_2$ be the set of integers labeled $m$, and set $L$ to be 0. If such a $(k_1, k_2)$ exists, then we adjoin $\sigma(k_1,k_2)$ to $\tau_{m-1}$. Now we remove the integers $k_1$ through $k_2$ from $S_1$ and $S_2$; we adjoin the integer $k_2+1$ in $S_1$; and we set $L$ to be $k_1$. We iterate this process, adding type 2 $\sigma$'s to $\tau_m$, until there are no more pairs $(k_1,k_2)$. For each integer $i$ remaining in $S_1$ and $S_2$, excluding those integers we have adjoined to $S_1$, we adjoin $\sigma(i)$ to $\tau_{m-1}$. Let $\lambda'$ be obtained from $\lambda$ by making those integers labeled $m-1$ exactly the integers in $S_1$ and removing any integers labeled $m$. Now we iterate this process applied to $\lambda'$ to obtain $\tau_{m-2}$ and so on. Let $\tau(m)$ consist of $\sigma(i)$ with marked $i$ for those integers $i$ labeled $m$ in the original $\lambda$. This completes the proof. 
 \end{proof}

\section{Tree formulation}\label{trees}
Each respecting $m$-tuple corresponds to a certain tree which we call a dyadic-partition tree $T$. Such a tree $T$ is a rooted tree whose vertices lie at certain points in $\mathbb{Z}^2$.

The root lie at $(0,0)$. At any point in $\mathbb{Z}^2$ there may be at most one vertex. If a vertex $v$ of $T$ lies at the point $(x,y)$, then there are three possibilities: 1. $v$ is a leaf.  2. $v$ has children at $(x-k+i, y-1)$ for some $k\geq 1$ and all $0 \leq i \leq k-1$. The child vertex at $(x-k, y-1)$ is called a leftmost child and is not a leaf. 3. $v$ has one child lying at $(x, y-1)$ (not called a leftmost child). 

$T$ determines an $m$-dyadic partition of 1 $\pi(T) $ by including in the multiset $\pi(T)$ those integers $x$ such that either a leaf or a leftmost child lies at $(x,y)$, and such an $x$ is labeled $y$. 

\section{Formula for an arbitrary finite sum}

\begin{theorem} \label{t formula}
 \[
( b_1 + \ldots +b_m)(i) = \sum_{\lambda \in \Lambda_m} f_i(\lambda, \vec{b}).
 \]
\end{theorem}
\begin{proof}
We use induction on $m$.  For $m=1$, the left side is $b_1(i)$, and the only $\lambda$ in $\Lambda_1$ has $\lambda(0)=1$, applying the definition of $f_i$ we also get $b_1(i)$. Assume the statement is true for some $m \geq 1$. Then using 
\[
b_1+ \ldots b_{m+1} = (b_1+ \ldots b_{m-1})+ (b_{m}+ b_{m+1})
\]
we see that we must replace each $b_{m}(i)$ in the induction hypothesis with the substitution 
\[
b_m(i) \mapsto b_m(i)+ b_{m+1}(i) + \sum_{j=1}^\infty b_{m}(i-j)b_{m+1}(i-j)\prod_{k=i-j+1}^{i-1}(b_{m}(k)+b_{m+1}(k)).
\]
Using the tree formulation, suppose $b_m(i)$ corresponds to a vertex $v$ at $(x,-m+1)$ with paren vertex $u$. On the right side of the above substitution, we expand into monomials. Choosing $b_m(i)$ corresponds to making $v$ a leaf. Choosing $b_{m+1}(i)$ corresponds to giving $v$ a child at $(x,-m)$. Choosing the $j$th term in the sum corresponds to giving $u$ $j$ children at $(x-j+k, -m+1)$ for $0 \leq k \leq j-1$ such that the leftmost child has one child vertex at $(x-j, -m)$, and the vertex at $(x-j+k, -m+1)$ is a leaf if $b_{m}(k)$ is chosen. Otherwise, if $b_{m+1}(k)$, then that vertex has one child at $(x-j+k, -m)$. Thus we must show that the resulting trees that have more than vertex at a single point cancel each other out. By induction hypothesis, such overlapping vertices can only occur at $y$-coordinate equal to $-m+1$ or $-m$, and if no vertices overlap at $y$-coordinate $-m+1$, then no vertices overlap at $y$-coordinate $-m$. Let $(x,-m+1)$ be the location of two overlapping vertices $v_1$ and $v_2$ with $x$ maximal, such that $u_1$ and $u_2$ are their respective parent vertices with $x$ coordinates maximal. Suppose without loss of generality that $u_1$ has $x$-coordinate $x_1$ which is higher than that of $u_2$, $x_2$.  

Case1: Suppose without loss of generality that $v_1$ is a leftmost child and $v_2$ is not. Then $v_1$ and its child contribute a factor of 
\[
b_{m}(i+x)b_{m+1}(i+x),
\]  
and summing over the two trees where $v_2$ is a leaf and non-leaf contribute a factor of 
\[
b_{m}(i+x)+b_{m+1}(i+x).
\]
Thus these factors multiply to 0 in $\mathbb{F}_2$.  

Case 2: Suppose $v_1$ and $v_2$ are both leftmost children. Thus $u_1$'s children contribute a factor of 
\[
b_{m}(i+x)b_{m+1}(i+x) \prod_{k=x+1}^{x_2}(b_{m}(i+k)+b_{m+1}(i+k))
\]
and $u_2$'s children contribute a factor of 
\[
b_{m}(i+x)b_{m+1}(i+x) \prod_{k=x+1}^{x_2-1}(b_{m}(i+k)+b_{m+1}(i+k)).
\]
When $u_2$ has one non-leftmost child, then that child contributes 
\[
b_{m}(i+x_2)+b_{m+1}(i+x_2)).
\]
Summing over these two contributions from $u_2$'s children against the contribution from $u_1$'s children yields 0 in $\mathbb{F}_2$. 

Case 3: Suppose neither $v_1$ and $v_2$ is a leftmost child and $x<x_2$. Then there exists a pair of overlapping vertices which are dealt with as in case 1 or case 2. 

Case 4: Suppose neither $v_1$ and $v_2$ is a leftmost child and $x=x_2$. Then this case is dealt with in case 2. 

These are the ways that two vertices may overlap. This completes the proof.
\end{proof}

\section{Further Work}

\begin{itemize} 

\item Use the formula for addition to construct formulas for multiplication of 2 factors and $m$ factors in base 2. Express such multiplication formula in terms of directed graphs. 

\end{itemize}

 \end{document}